\documentclass{article}
\usepackage[margin=25mm]{geometry}

\usepackage{amsmath, amssymb}
\usepackage{graphicx, wrapfig} 
\usepackage{amsthm}
\usepackage{url}
\usepackage{color}
\usepackage{bm}
\usepackage{xspace}
\usepackage{hyperref}

\theoremstyle{plain}
\newtheorem{theorem}{Theorem}

\theoremstyle{definition}
\newtheorem{definition}{Definition}
\newtheorem{example}{Example}

\newtheorem{proposition}{Proposition}
\newtheorem{lemma}{Lemma}
\newtheorem{corollary}{Corollary}

\newtheorem{remark}{Remark}

\newcommand{\II}{\mbox{I\hspace{-0.5pt}I}}
\newcommand{\IIa}{\mbox{I\hspace{-0.5pt}Ia}}
\newcommand{\IIb}{\mbox{I\hspace{-0.5pt}Ib}}
\newcommand{\III}{\mbox{I\hspace{-0.5pt}I\hspace{-0.5pt}I}}
\newcommand{\IIIa}{\mbox{I\hspace{-0.5pt}I\hspace{-0.5pt}I$\alpha$}}
\newcommand{\IIIc}{\mbox{I\hspace{-0.5pt}I\hspace{-0.5pt}Ic}}

\title{The switch pair of link diagrams}
\author{Naoki Sakata\thanks{Advanced Institute for Materials Research (AIMR), Tohoku University, 2-1-1 Katahira, Aoba-ku, Sendai, Miyagi, 980-8577, Japan. Email: sakata@casis.sakura.ne.jp},  
Ayaka Shimizu\thanks{Center for Soft Matter Physics, Ochanomizu University, 2-1-1, Otsuka, Bunkyo-ku, Tokyo, 112-8610, Japan. Email: shimizu.ayaka@ocha.ac.jp, shimizu1984@gmail.com} 
and Koya Shimokawa\thanks{Department of Mathematics, Ochanomizu University, 2-1-1, Otsuka, Bunkyo-ku, Tokyo, 112-8610, Japan. 
Research Institute for Science and Technology at Tokyo University of Science,  Division of Joint Research of Geometry and Natural Science, 1-3 Kagurazaka, Shinjuku-ku, Tokyo, 162-8601, Japan. Email: shimokawa.koya@ocha.ac.jp}}
\date{\today}

\begin{document}

\maketitle

\begin{abstract}
We introduce the switch pair of a link diagram and use it to establish a lower bound on the number of certain types of Reidemeister moves required to transform one diagram into the other for a given pair of diagrams of the same link. 
We also investigate the relationship between the switch pair and the OU number through the non-self OU sequence. 
\end{abstract}

\section{Introduction}

In the study of ring polymers, threading plays an important role in understanding polymer melts (\cite{SG}). 
Let $k_1$, $k_2$ be knots in $\mathbb{R}^3$ and let $F$ be a surface such that $\partial F= k_2$. 
We say {\it $k_1$ threads $F$} if $k_1$ intersects $F$ transversely. 
Effective methods for detecting whether $k_1$ threads $F$ have been studied, in particular when $F$ is a minimal-area surface bounded by $k_2$ (\cite{CSSM, SG}). 
In this paper, we investigate threading diagrammatically, considering checkerboard surfaces as $F$. 
Motivated by this threading, we define the switch pair to measure the complexity of link diagrams. \\

Let $L=k_1 \cup k_2 \cup \cdots \cup k_m$ be an oriented ordered $m$-component link in $\mathbb{R}^3$. 
Let $D=K_1 \cup K_2 \cup \cdots \cup K_m$ be a diagram of $L$ on $S^2$, where $K_i$ corresponds to a knot component $k_i$ ($i=1, 2, \dots , m$). 
Let $D \setminus K_i$ denote the diagram that is obtained from $D$ by deleting $K_i$. 
Fix a checkerboard coloring of $D \setminus K_i$. 
Then we obtain a surface $F_1$ (resp.~$F_2$) in $\mathbb{R}^3$ such that $\partial F_1=L \setminus k_i$ (resp.~$\partial F_2=L\setminus k_i$) by attaching suitable half-twisted bands to the regions of $D\setminus K_i$ colored black (resp.~white) at its crossings of $D\setminus K_i$. 
We call such a surface a checkerboard surface of $D\setminus K_i$. 
In this diagram $D$, the non-self crossings between $K_i$ and $D \setminus K_i$ divide $K_i$ into paths whose interiors contain no non-self crossings. 
We can see that $k_i$ threads $F_1$ (resp.~$F_2$) if $K_i$ has a path contained in a black (resp.~white) region $R$ such that one endpoint on $\partial R$ is an overcrossing and the other is an undercrossing. 
We define the switch pair. 

\medskip 
\begin{definition}
Let $D=K_1 \cup K_2 \cup \cdots \cup K_m$ be a diagram of an $m$-component link. 
Fix a checkerboard coloring of $D\setminus K_i$ for a knot component $K_i$ ($i=1, 2, \dots , m$). 
Denote the black regions by $B_1, B_2, \dots , B_k$ and the white regions by $W_1, W_2, \dots , W_l$. 
For each region $R=B_j$ or $W_j$ of $D \setminus K_i$, let $p(R)$ denote the number of paths of $K_i$ contained in $R$ such that one endpoint on $\partial R$ is an overcrossing and the other is an undercrossing. 
We define the {\it switch pair of $K_i$} by 
$$P(K_i)=\left\{ \sum_{h=1}^k p(B_h), \sum_{h=1}^l p(W_h) \right\}.$$
\end{definition}
\medskip 

\begin{remark}
The value of $\sum_{h=1}^k p(B_h)$ (resp.~$\sum_{h=1}^l p(W_h)$) gives a lower bound on the number of times $k_i$ threads $F_1$ (resp.~$F_2$). 
\end{remark}
\medskip 

\begin{remark}
Since the switch pair is unordered, it does not depend on the choice of the checkerboard coloring. 
\end{remark}

\medskip 
\begin{example}
The diagram $D=K_1 \cup K_2$ in Figure \ref{fig-P-ex} has $P(K_1)= \{ 2,2 \}$ and $P(K_2)= \{ 0,2 \}$. 
\begin{figure}[ht]
\centering
\includegraphics[width=13cm]{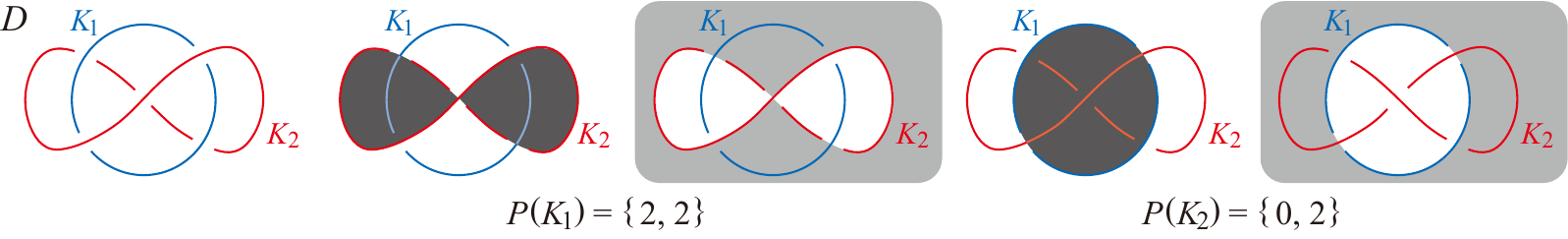}
\caption{A diagram $D=K_1 \cup K_2$ with $P(K_1)= \{ 2,2 \}$ and $P(K_2)= \{ 0,2 \}$. }
\label{fig-P-ex}
\end{figure}
\end{example}
\medskip 

\noindent The switch pair measures the complexity of link diagrams with respect to certain Reidemeister moves. 
Let $K_i$ be a component of a link diagram $D=K_1 \cup K_2 \cup \cdots \cup K_m$. 
In Section \ref{section-tuple-pair}, we define the Reidemeister moves of types \IIa $(K_i)$, \IIb $(K_i)$, and \IIIc $(K_i)$ that are specific types of Reidemeister moves of types \II ~and \III ~involving $K_i$ and other components.  
A {\it trivial diagram} is a diagram with no crossings. 
We prove the following theorems in Section \ref{section-tuple-pair}. 

\medskip 
\begin{theorem}
Let $D=K_1 \cup K_2 \cup \cdots \cup K_m$ be a diagram of an $m$-component link. 
For each $K_i$, the switch pair $P(K_i)$ is invariant under all Reidemeister moves except type \IIa $(K_i)$, \IIb $(K_i)$ or \IIIc $(K_i)$. 
\label{thm-P}
\end{theorem}
\medskip 

\begin{theorem}
For any positive integer $n$, there exists a diagram $D=K_1 \cup K_2$ of a trivial 2-component link such that for each $i \in \{ 1, 2 \}$, transforming $D$ into a trivial diagram requires at least $n$ Reidemeister moves of type \IIa $(K_i)$, \IIb $(K_i)$ or \IIIc $(K_i)$. 
\label{thm-P-R}
\end{theorem}
\medskip

For an oriented link diagram, the {\it non-self OU sequence} $f(K_i)$ is a cyclic sequence consisting of the letters $O$ and $U$ representing the crossing information of a component $K_i$ with respect to non-self crossings. 
In \cite{SSS-R3}, the authors defined the {\it OU number} $\Phi (K_i)$ from the non-self OU sequence and used it to give a lower bound on the necessary number of R\IIIa ~moves, where an R\IIIa ~move is a particular type of Reidemeister move of type \III. 
In this paper, we show that the switch pair $P(K_i)$ can also be computed from the non-self OU sequence $f(K_i)$. 
Moreover,  we define the tuple pair $T(K_i)=\{ (a_1, a_2, a_3, a_4), (b_1, b_2, b_3, b_4) \}$ which is obtained from the non-self OU sequence $f(K_i)$, and show that the OU number is expressed as $\Phi (K_i)=|a_3-a_4|=|b_3-b_4|$ and the switch pair is expressed as $P(K_i)=\{ a_3+a_4, b_3+b_4 \}$. 
Namely, the OU number and the switch pair are both obtained from the non-self OU sequence, more specifically, from the same entries $a_3, a_4, b_3$ and $b_4$ of the tuple pair. 
We also observe that the OU number and the switch pair play different roles in measuring the complexity of link diagrams with respect to Reidemeister moves (see Examples \ref{ex-R-ex2}, \ref{ex-Ra}, and Proposition \ref{prop-J}). \\

The rest of the paper is organized as follows. 
In Section \ref{section-preliminaries}, we review the non-self OU sequence and the OU number for link diagrams, and show how to compute the switch pair from the non-self OU sequence. 
In Section \ref{section-tuple-pair}, we define the tuple pair for non-self OU sequences, establish the relations among its entries, and revisit the OU number and the switch pair. 
By clarifying the behavior of the tuple pair under Reidemeister moves, we prove Theorems \ref{thm-P} and \ref{thm-P-R}. 
Finally, we examine Jablonowski's diagrams as examples for which the lower bounds on the number of Reidemeister moves of type \IIa, \IIb ~or \IIIc ~required to transform them into trivial diagrams are attained. 
ChatGPT was used to improve the language and readability of the manuscript.

\section{Non-self OU sequence, the OU number, and the switch pair}
\label{section-preliminaries}

In Section \ref{subsection-s}, we review the OU sequence and the non-self OU sequence. 
In Section \ref{subsection-n}, we recall the OU number. 
In Section \ref{subsection-p}, we investigate the switch pair.

\subsection{The non-self OU sequence}
\label{subsection-s}

Let $D$ be an oriented knot diagram on $S^2$. 
The {\it OU sequence of $D$} is a cyclic sequence consisting of the letters $O$ and $U$ that is obtained by traversing $D$ with the orientation and recording an overcrossing as $O$ and an undercrossing as $U$ for encountered crossings (see \cite{HNSY}). 
OU sequences of knot diagrams are completely characterized in \cite{HNSY}. \\

Let $D=K_1 \cup K_2 \cup \cdots \cup K_m$ be an oriented diagram of an $m$-component link on $S^2$. 
For each $i \in \{ 1, 2, \dots , m \}$, the {\it non-self OU sequence of $K_i$}, denoted by $f(K_i)$, is defined as a cyclic sequence of $O$ and $U$ that is obtained by traversing $K_i$ with the orientation and recording an overcrossing as $O$ and an undercrossing as $U$ for encountered {\it non-self} crossings (see \cite{SSS-R3}). 
If $K_i$ has no non-self crossings, we define $f(K_i)$ to be the empty sequence $\emptyset$. 

\medskip 
\begin{example}
The diagram $D=K_1 \cup K_2$ shown in Figure \ref{fig-P-ex} has $f(K_1)=OUOU$, $f(K_2)=OOUU$. 
\label{ex-OUs}
\end{example}
\medskip 

\noindent Note that the length $|f(K_i)|$ is always even. 
Non-self OU sequences are completely characterized in \cite{SSS-ch} for $2$-component link diagrams.

\subsection{The OU number}
\label{subsection-n}

In this subsection, we review the OU number that was introduced in \cite{SSS-R3}.

\medskip 
\begin{definition}
Let $D=K_1 \cup K_2 \cup \cdots \cup K_m$ be an oriented diagram of an $m$-component link. 
Let $f(K_i)$ be the non-self OU sequence of a knot component $K_i$ ($i=1, 2, \dots , m$). 
Let $S$ be a non-cyclic sequence obtained from $f(K_i)$ by choosing an initial letter. 
Let $N_o^O$ (resp.~$N_e^O$) be the number of $O$'s in $S$ that are in odd (resp.~even) positions. 
Let $N_o^U$ (resp.~$N_e^U$) be the number of $U$'s in $S$ that are in odd (resp.~even) positions. 
The {\it OU number of $K_i$}, denoted by $\Phi (K_i)$, is the value of $\frac{1}{2}|N_o^O+N_e^U-N_e^O-N_o^U|$. 
\label{def-Phi}
\end{definition}
\medskip 

\medskip 
\begin{example}
The diagram $D=K_1 \cup K_2$ shown in Figure \ref{fig-P-ex} has $\Phi(K_1)=2$, $\Phi(K_2)=0$. 
\end{example}
\medskip 

\noindent Note that if $K_i$ has no non-self crossings, then $\Phi (K_i)=0$. 
The OU number is independent of the orientation of $D$. 
We give a simpler definition of the OU number
\footnote{
An alternative definition is also given in \cite{SSS-R3} as follows: 
Let $D=K_1 \cup K_2 \cup \cdots \cup K_m$ be an oriented diagram of an $m$-component link. 
From the non-self OU sequence $f(K_i)$ of $K_i$ ($i \in \{ 1, 2, \dots , m \}$),  remove consecutive pairs $OO$ or $UU$ repeatedly until there are no such pairs in the sequence. 
The OU number $\Phi (K_i)$ is half the number of letters in the resulting sequence. 
}. 

\medskip 
\begin{proposition}
Let $f(K_i)$ be the non-self OU sequence of $K_i$. 
Let $S$ be a non-cyclic sequence obtained from $f(K_i)$ by choosing an initial letter. 
Then we have $\Phi (K_i)=|N_o^O-N_e^O|$. 
\label{prop-Phi-def}
\end{proposition}
\medskip 

\begin{proof}
By Definition \ref{def-Phi}, we have $\Phi (K_i)= \frac{1}{2}|N_o^O+N_e^U-N_e^O-N_o^U|$ for any non-cyclic sequence $S$ obtained from $f(K_i)$ by choosing an initial letter. 
Recall that $|f(K_i)|$ is even. 
Let $|f(K_i)|=2N$, where $N$ is a non-negative integer. 
Since $N_o^O+N_o^U=N_e^O+N_e^U=N$, we have $N_o^U=N-N_o^O$, $N_e^U=N-N_e^O$. 
By substituting these expressions, we obtain $\Phi (K_i)=|N_o^O-N_e^O|$. 
\end{proof}
\medskip 

\noindent In \cite{SSS-R3}, a specific type of a Reidemeister move of type \III ~is considered. 

\medskip 
\begin{definition}
A Reidemeister move of type \III ~is a move among three segments, say the upper, middle, and lower segments. 
For a Reidemeister move of type \III, if the upper and middle segments belong to distinct components, and the middle and lower segments also belong to distinct components, we call the move a {\it Reidemeister move of type \IIIa}, or an {\it R\IIIa ~move}.  
If the middle segment belongs to a component $K_i$, we denote it by R\IIIa $(K_i)$ and also call it an R\IIIa $(K_i)$ move. 
\end{definition}
\medskip 

\noindent The following theorems are shown in \cite{SSS-R3}. 

\medskip 
\begin{theorem}[\cite{SSS-R3}, Theorem 1]
The OU number $\Phi (K_i)$ is invariant under all Reidemeister moves except type \IIIa $(K_i)$.
\label{thm-OU}
\end{theorem}
\medskip 

\begin{theorem}[\cite{SSS-R3}, Theorem 4]
For any positive integer $n$, there exists a diagram $D$ of a trivial 2-component link such that transforming $D$ into a trivial diagram requires at least $n$ R\IIIa ~moves. 
\end{theorem}
\medskip 

\noindent Let $\# O (f(K_i))$ (resp.~$\# U(f(K_i))$) denote the number of $O$'s (resp.~$U$'s) in $f(K_i)$. 
We have the following. 

\medskip 
\begin{proposition}[\cite{SSS-R3}, Lemma 1 and Corollary 2]
The following holds. 
$$\Phi (K_i) \equiv \# O (f(K_i)) \equiv \sum_{j \neq i} lk(K_i, K_j) \pmod{2}.$$ 
\label{prop-Phi-O}
\end{proposition}

\noindent Note that $\# O(f(K_i)) \equiv \# U(f(K_i)) \pmod{2}$ since the length $|f(K_i)|$ is even.

\subsection{The switch pair}
\label{subsection-p}

\noindent The switch pair $P(K_i)$ can be computed from the non-self OU sequence $f(K_i)$ as follows. 

\medskip 
\begin{proposition}
Let $D=K_1 \cup K_2 \cup \cdots \cup K_m$ be an oriented diagram of an $m$-component link. 
Suppose that $K_i$ has non-self crossings.
There are two ways to partition the cyclic sequence $f(K_i)$ into consecutive pairs of letters. 
For each partition, count the pairs of the form $OU$ or $UO$. 
The two resulting numbers form the switch pair $P(K_i)$. 
If $K_i$ has no non-self crossings, namely, $f(K_i)=\emptyset$, then $P(K_i)=\{ 0, 0 \}$. 
\label{prop-P-calculation}
\end{proposition}
\medskip 

\begin{proof}
Fix a checkerboard coloring of $D \setminus K_i$. 
As we traverse $K_i$, we encounter black regions and white regions alternately at non-self crossings of $K_i$. 
In each of the two partitions, each pair of letters represents a path of $K_i$ in a black or white region. 
\end{proof}
\medskip 

\begin{example}
For the diagram $D=K_1 \cup K_2$ in Figure \ref{fig-P-ex}, we have $f(K_1)=OUOU$ with the two partitions $OU/OU/$ and $UO/UO/$. 
Hence $P(K_1)=\{ 2,2 \}$. 
For $K_2$, we have $f(K_2)=OOUU$ with the two partitions $OO/UU/$ and $OU/UO/$, and hence $P(K_2)=\{ 0, 2\}$. 
\end{example}
\medskip 

\noindent The following corollary follows from Proposition \ref{prop-P-calculation}. 

\medskip 
\begin{corollary}
If $P(K_i)= \{ s, t \}$, then $s, t \leq \frac{1}{2} | f(K_i) |$. 
\end{corollary}
\medskip


\section{Tuple pairs}
\label{section-tuple-pair}

In Section \ref{subsection-t1}, we define the tuple pair for a non-self OU sequence $f(K_i)$ of a component $K_i$ of a link diagram. 
In Section \ref{subsection-t2}, we investigate the behavior of tuple pairs under Reidemeister moves and prove Theorems \ref{thm-P} and \ref{thm-P-R}. 
In Section \ref{subsection-J}, we observe Jablonowski's diagrams.

\subsection{Tuple pair}
\label{subsection-t1}

\begin{definition}
Let $D=K_1 \cup K_2 \cup \cdots \cup K_m$ be an oriented diagram of an $m$-component link. 
Suppose that $K_i$ has non-self crossings.
Partition the cyclic sequence $f(K_i)$ into consecutive pairs of letters in two ways. 
For each partition, record the numbers of pairs of the forms $OO$, $UU$, $OU$, and $UO$ in this order as a $4$-tuple. 
Denote the two resulting tuples by $(a_1, a_2, a_3, a_4)$ and $(b_1, b_2, b_3, b_4)$. 
We denote the pair of the tuples by $T(K_i)=\{ (a_1, a_2, a_3, a_4), (b_1, b_2, b_3, b_4) \}$ and call it the {\it tuple pair of $K_i$}. 
When $K_i$ has no non-self crossings, we define $T(K_i)=\{ (0,0,0,0), (0,0,0,0) \}$. 
We also represent the entries by a matrix 
$M(K_i)= \begin{pmatrix}
a_1 & a_2 & a_3 & a_4 \\
b_1 & b_2 & b_3 & b_4
\end{pmatrix}$ and consider this up to swapping rows. 
\end{definition}
\medskip 

\begin{example}
For a non-self OU sequence $f(K_i)=OUOUUOOU$, we have two partitions $OU/OU/UO/OU/$ and $UO/UU/OO/UO/$, and the tuple pair is $T(K_i)= \{ (0,0,3,1), (1,1,0,2) \}$. 
\end{example}
\medskip 

\noindent Recall that $\# O (f(K_i))$ (resp.~$\# U(f(K_i))$) denotes the number of $O$'s (resp.~$U$'s) in $f(K_i)$. 
We have the following. 

\medskip 
\begin{proposition}
Let $D=K_1 \cup K_2 \cup \cdots \cup K_m$ be an oriented diagram of an $m$-component link. 
For the tuple pair $T(K_i)$ of a knot component $K_i$ ($i=1, 2, \dots , m$), we have the following. 
\begin{itemize}
\item[(1)] $2a_1+a_3+a_4=2b_1+b_3+b_4=\# O(f(K_i))\equiv \sum_{j \neq i} lk(K_i, K_j) \pmod{2}$,
\item[(2)] $2a_2+a_3+a_4=2b_2+b_3+b_4=\# U(f(K_i))\equiv \sum_{j \neq i} lk(K_i, K_j) \pmod{2}$,
\item[(3)] $a_2-a_1=b_2-b_1$,
\item[(4)] $a_3+b_3=a_4+b_4$,
\item[(5)] $a_4-a_3=b_3-b_4$.
\end{itemize}
\label{prop-formula-O}
\end{proposition}

\begin{proof}
The equalities in (1) and (2) hold by definition. 
The congruences in (1) and (2) follow from Proposition \ref{prop-Phi-O}. 
The equation (3) is obtained by subtracting equation (1) from equation (2). 
For (4), when $\# O(f(K_i)),~ \# U(f(K_i)) \geq 1$, $a_3+b_3$ (resp.~$a_4+b_4$) is the number of transitions from $O$ to $U$ (resp.~$U$ to $O$) in $f(K_i)$. 
Hence $a_3+b_3=a_4+b_4$. 
The equality also holds when $\# O(f(K_i))=0$ or $\# U(f(K_i))=0$. 
The equality (5) is obtained from (4). 
\end{proof}
\medskip 

\noindent The switch pair $P(K_i)$ and the OU number $\Phi (K_i)$ can be computed from the tuple pair as follows. 

\medskip 
\begin{proposition}
Let $D=K_1 \cup K_2 \cup \cdots \cup K_m$ be an oriented diagram of an $m$-component link. 
For the tuple pair $T(K_i)=\{ (a_1, a_2, a_3, a_4), (b_1, b_2, b_3, b_4) \}$ of a knot component $K_i$, we have 
\begin{itemize}
\item[(i)] $P(K_i)=\{ a_3+a_4, b_3+b_4 \}$,  
\item[(ii)] $\Phi (K_i)=|a_1+a_3-b_1-b_3|$. 
\end{itemize}
\label{prop-Phi-a3}
\end{proposition}
\medskip 

\begin{proof}
\begin{itemize}
\item[(i)] We have the equality by Proposition \ref{prop-P-calculation}. 
\item[(ii)] Let $S$ be a non-cyclic sequence obtained from $f(K_i)$ by choosing an initial letter. 
By Proposition \ref{prop-Phi-def}, we have $\Phi (K_i)=|N_o^O-N_e^O|$ for $S$. 
We have $N_o^O=a_1+a_3$, $N_e^O=b_1+b_3$ by counting the first letter of each pair for the partitions. 
Hence, $\Phi (K_i)=|a_1+a_3-b_1-b_3|$ holds. 
\end{itemize}
\end{proof}
\medskip

\noindent The eight entries of the tuple pair $T(K_i)$ are expressed in terms of five variables $p,~q,~r,~O,~U$ as follows. 

\medskip 
\begin{proposition}
Set $p=a_3+a_4$, $q=b_3+b_4$, $r=a_3-a_4$, $O=\# O(f(K_i))$, $U=\# U (f(K_i))$. Then 
$$a_1=\frac{O-p}{2}, \ a_2=\frac{U-p}{2}, \ a_3=\frac{p+r}{2}, \ a_4=\frac{p-r}{2}, \ b_1=\frac{O-q}{2}, \ b_2=\frac{U-q}{2}, \ b_3=\frac{q-r}{2}, \ b_4=\frac{q+r}{2}.$$
\label{prop-pqr}
\end{proposition}

\begin{proof}
The expressions for $a_3$ and $a_4$ follow directly from the definitions of $p$ and $r$.  
We have $b_3-b_4=-r$ by the equality (5) of Proposition \ref{prop-formula-O}, and obtain the expressions for $b_3$ and $b_4$. 
By the equality (1) (resp.~(2)) of Proposition \ref{prop-formula-O}, we have the expressions for $a_1$, $b_1$ (resp.~$a_2$, $b_2$). 
\end{proof}
\medskip 

\noindent We can express the switch pair $P(K_i)$ and the OU number $\Phi (K_i)$ in terms of $p, q, r$ as follows. 

\medskip 
\begin{corollary}
For $p, q, r$ as defined above, we have the following. 
\begin{itemize}
\item[(i)] $P(K_i)=\{ p, q \} .$ 
\item[(ii)] $\Phi (K_i)=|r|$.
\end{itemize}
\label{cor-pqr}
\end{corollary}
\medskip 

\begin{proof}
It follows from Propositions \ref{prop-Phi-a3} and \ref{prop-pqr}. 
\end{proof}
\medskip

\noindent The following corollary shows a relationship between the switch pair $P(K_i)$ and the OU number $\Phi (K_i)$. 

\medskip 
\begin{corollary}
Let $D= K_1 \cup K_2 \cup \cdots \cup K_m$ be an oriented diagram of an $m$-component link. 
For $P(K_i)= \{ p, q \}$, we have
\begin{itemize}
\item[(1)] $\Phi (K_i) \leq p,  q \leq \min \{ \# O(f(K_i)), \#U (f(K_i)) \}$, 
\item[(2)] $p, q \equiv \Phi (K_i) \equiv \# O(f(K_i)) \equiv \sum_{j\neq i} lk(K_i, K_j) \pmod{2}.$
\end{itemize}
\end{corollary}

\medskip 
\begin{proof}
\begin{itemize}
\item[(1)] We obtain the first inequality by comparing $p=a_3+a_4$, $q=b_3+b_4$ and $\Phi(K_i)=|r|=|a_3-a_4|=|b_4-b_3|$. 
The second inequality follows from Proposition \ref{prop-formula-O} (1) and (2). 
\item[(2)] It follows from Propositions \ref{prop-Phi-O} and \ref{prop-formula-O} (1). 
\end{itemize}
\end{proof}
\medskip

\begin{remark}
As mentioned in \cite{HNSY}, the bridge number of a knot diagram $D$ is equal to the number of maximal blocks of consecutive $O$'s in its OU sequence. 
For non-self OU sequences of link diagrams, the value of $\frac{p+q}{2}$ for $P(K_i)= \{ p, q \}$, which is half the number of transitions between $O$ and $U$ in the non-self OU sequence, represents a notion analogous to the bridge number, say the non-self bridge number. 
The value of $\frac{p+q}{2}$ is zero if the non-self OU sequence is of the form $f(K_i)= \emptyset , \ O^\alpha$, or $U^\beta$ for some positive integer $\alpha$ or $\beta$. 
For other cases, if $f(K_i)=O^{\alpha_1}U^{\beta_1}O^{\alpha_2}U^{\beta_2} \cdots O^{\alpha_n}U^{\beta_n}$, where all the exponents are positive integers, then $\frac{p+q}{2}=n$. 
The switch pair can be considered as a breakdown of the non-self bridge number. 
\end{remark}

\subsection{Behavior under Reidemeister moves}
\label{subsection-t2}

\noindent We define the Reidemeister moves of types \IIa$(K_i)$ and \IIb$(K_i)$. 

\medskip 
\begin{definition}
Let $D=K_1 \cup K_2 \cup \cdots \cup K_m$ be a diagram of an $m$-component link. 
A Reidemeister move of type \II ~is said to be of type \IIa$(K_i)$ (resp.~\IIb$(K_i)$), or an R\IIa$(K_i)$ move (resp.~R\IIb$(K_i)$ move), if it involves two distinct components $K_i$ and $K_j$ ($i \neq j$) and creates or removes two overcrossings (resp.~undercrossings) of $K_i$, where the neighboring non-self crossings of $K_i$ are both undercrossings (resp.~overcrossings). 
(See Figure \ref{fig-R2}.)
\begin{figure}[ht]
\centering
\includegraphics[width=11cm]{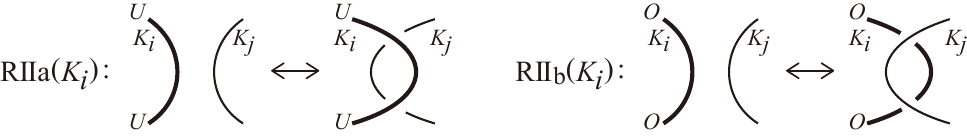}
\caption{Reidemeister moves of type \IIa $(K_i)$ and \IIb $(K_i)$. }
\label{fig-R2}
\end{figure}
\end{definition}
\medskip 

\noindent Note that an R\IIa $(K_i)$ move may also be an R\IIb $(K_j)$ move for some $j \neq i$. 
A Reidemeister move of type \IIa $(K_i)$ (resp.~\IIb $(K_i)$) transforms $UU$ into $UOOU$ (resp.~$OO$ into $OUUO$), or vice versa, in the non-self OU sequence $f(K_i)$. 
We also define a Reidemeister move of type \IIIc$(K_i)$, which is a special case of type \IIIa. 

\medskip 
\begin{definition}
Let $D=K_1 \cup K_2 \cup \cdots \cup K_m$ be a diagram of an $m$-component link. 
A Reidemeister move of type \III ~is said to be of type \IIIc$(K_i)$, or an R\IIIc$(K_i)$ move, if it is of type \IIIa $(K_i)$ where the neighboring non-self crossings of $K_i$ consist of one overcrossing and one undercrossing. 
(See Figure \ref{fig-R3}.)
\begin{figure}[ht]
\centering
\includegraphics[width=10cm]{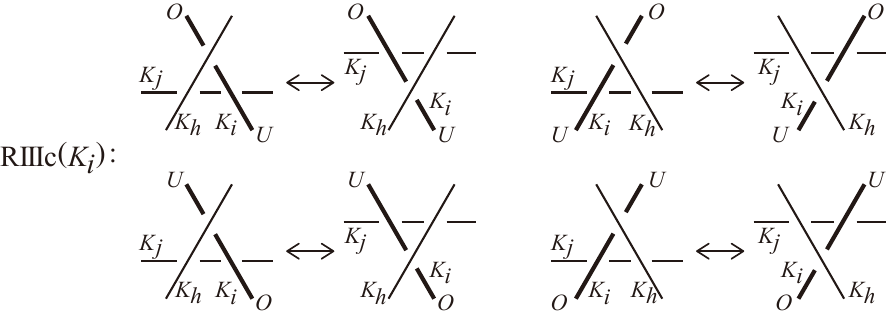}
\caption{Reidemeister moves of type \IIIc $(K_i)$.}
\label{fig-R3}
\end{figure}
\end{definition}
\medskip 

\noindent A Reidemeister move of type \IIIc $(K_i)$ transforms $OUOU$ into $OOUU$ or $UOUO$ into $UUOO$, or vice versa, in the non-self OU sequence $f(K_i)$.

\medskip 
\begin{example}
A sequence of Reidemeister moves that includes R\IIa , R\IIb , and R\IIIc ~moves is shown in  Figure \ref{fig-R-ex}. 
\begin{figure}[ht]
\centering
\includegraphics[width=14cm]{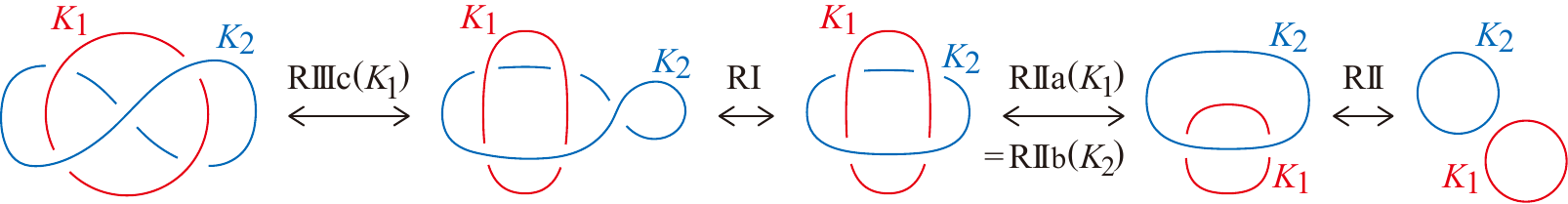}
\caption{A sequence of Reidemeister moves that includes R\IIa, R\IIb, and R\IIIc. }
\label{fig-R-ex}
\end{figure}
\end{example}

\medskip
\begin{remark}
An R\IIIc $(K_i)$ move can be realized by an R\IIa $(K_i)$ or R\IIb $(K_i)$ move, an R\IIIa $(K_i)$ move that is not an R\IIIc $(K_i)$ move, and an R\II ~move that is neither an R\IIa $(K_i)$ nor R\IIb $(K_i)$ move as shown in Figure \ref{fig-R3-R2}. 
\begin{figure}[ht]
\centering
\includegraphics[width=10cm]{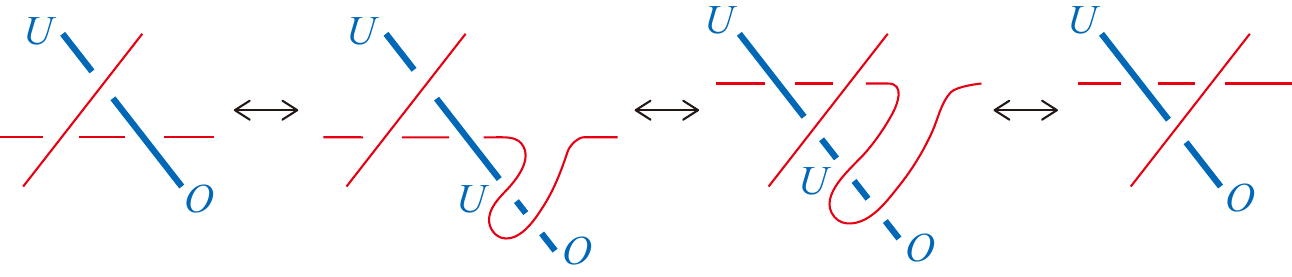}
\caption{An R\IIIc $(K_i)$ move is realized by an R\IIb $(K_i)$ move, an R\IIIa $(K_i)$ move that is not an R\IIIc $(K_i)$ move, and an R\II ~move that is neither an R\IIa $(K_i)$ nor R\IIb $(K_i)$ move, where the knot component $K_i$ is thickened. }
\label{fig-R3-R2}
\end{figure}
\end{remark}
\medskip

\noindent There are no changes in the non-self OU sequence $f(K_i)$ under Reidemeister moves that involve only one component, and therefore the tuple pair $T(K_i)$ remains unchanged. 
For the Reidemeister moves of types \II ~and \III ~that involve distinct components, changes in $f(K_i)$ and $M(K_i)$ are listed below. 

\medskip 
\begin{tabular}{|l|c|l|} \hline
R move & $f(K_i) \leftrightarrow f(K'_i)$ & \hspace{18mm} $M(K_i) \leftrightarrow M(K'_i)$ \\ \hline 
R\IIa$(K_i)$ & $\cdots UU \cdots \leftrightarrow \cdots UOOU \cdots$ & $\begin{pmatrix}
a_1 & a_2 & a_3 & a_4 \\
b_1 & b_2 & b_3 & b_4
\end{pmatrix} \leftrightarrow \begin{pmatrix}
a_1 & a_2-1 & a_3+1 & a_4+1 \\
b_1+1 & b_2 & b_3 & b_4
\end{pmatrix}$ \\ \hline 
R\IIb$(K_i)$ & $\cdots OO \cdots \leftrightarrow \cdots OUUO \cdots$ & $\begin{pmatrix}
a_1 & a_2 & a_3 & a_4 \\
b_1 & b_2 & b_3 & b_4
\end{pmatrix} \leftrightarrow \begin{pmatrix}
a_1-1 & a_2 & a_3+1 & a_4+1 \\
b_1 & b_2+1 & b_3 & b_4
\end{pmatrix}$ \\ \hline 
Other R\II & $\cdots OO \cdots \leftrightarrow \cdots OOOO \cdots$ & $\begin{pmatrix}
a_1 & a_2 & a_3 & a_4 \\
b_1 & b_2 & b_3 & b_4
\end{pmatrix} \leftrightarrow \begin{pmatrix}
a_1+1 & a_2 & a_3 & a_4 \\
b_1+1 & b_2 & b_3 & b_4
\end{pmatrix}$ \\ \hline 
Other R\II & $\cdots UU \cdots \leftrightarrow \cdots UUUU \cdots$ & $\begin{pmatrix}
a_1 & a_2 & a_3 & a_4 \\
b_1 & b_2 & b_3 & b_4
\end{pmatrix} \leftrightarrow \begin{pmatrix}
a_1 & a_2+1 & a_3 & a_4 \\
b_1 & b_2+1 & b_3 & b_4
\end{pmatrix}$ \\ \hline 
Other R\II & $\cdots OU \cdots \leftrightarrow \cdots OOOU \cdots$ & $\begin{pmatrix}
a_1 & a_2 & a_3 & a_4 \\
b_1 & b_2 & b_3 & b_4
\end{pmatrix} \leftrightarrow \begin{pmatrix}
a_1+1 & a_2 & a_3 & a_4 \\
b_1+1 & b_2 & b_3 & b_4
\end{pmatrix}$ \\ \hline 
Other R\II & $\cdots OU \cdots \leftrightarrow \cdots OUUU \cdots$ & $\begin{pmatrix}
a_1 & a_2 & a_3 & a_4 \\
b_1 & b_2 & b_3 & b_4
\end{pmatrix} \leftrightarrow \begin{pmatrix}
a_1 & a_2+1 & a_3 & a_4 \\
b_1 & b_2+1 & b_3 & b_4
\end{pmatrix}$ \\ \hline 
Other R\II & $\cdots UO \cdots \leftrightarrow \cdots UOOO \cdots$ & $\begin{pmatrix}
a_1 & a_2 & a_3 & a_4 \\
b_1 & b_2 & b_3 & b_4
\end{pmatrix} \leftrightarrow \begin{pmatrix}
a_1+1 & a_2 & a_3 & a_4 \\
b_1+1 & b_2 & b_3 & b_4
\end{pmatrix}$ \\ \hline 
Other R\II & $\cdots UO \cdots \leftrightarrow \cdots UUUO \cdots$ & $\begin{pmatrix}
a_1 & a_2 & a_3 & a_4 \\
b_1 & b_2 & b_3 & b_4
\end{pmatrix} \leftrightarrow \begin{pmatrix}
a_1 & a_2+1 & a_3 & a_4 \\
b_1 & b_2+1 & b_3 & b_4
\end{pmatrix}$ \\ \hline 
R\IIIc$(K_i)$ & $\cdots OOUU \cdots \leftrightarrow \cdots OUOU \cdots$ & $\begin{pmatrix}
a_1 & a_2 & a_3 & a_4 \\
b_1 & b_2 & b_3 & b_4
\end{pmatrix} \leftrightarrow \begin{pmatrix}
a_1-1 & a_2-1 & a_3+2 & a_4 \\
b_1 & b_2 & b_3-1 & b_4+1
\end{pmatrix}$ \\ \hline 
R\IIIc$(K_i)$ & $\cdots UOUO \cdots \leftrightarrow \cdots UUOO \cdots$ & $\begin{pmatrix}
a_1 & a_2 & a_3 & a_4 \\
b_1 & b_2 & b_3 & b_4
\end{pmatrix} \leftrightarrow \begin{pmatrix}
a_1+1 & a_2+1 & a_3 & a_4-2 \\
b_1 & b_2 & b_3-1 & b_4+1
\end{pmatrix}$ \\ \hline 
Other R\IIIa$(K_i)$ & $\cdots OOUO \cdots \leftrightarrow \cdots OUOO \cdots$ & $\begin{pmatrix}
a_1 & a_2 & a_3 & a_4 \\
b_1 & b_2 & b_3 & b_4
\end{pmatrix} \leftrightarrow \begin{pmatrix}
a_1 & a_2 & a_3+1 & a_4-1 \\
b_1 & b_2 & b_3-1 & b_4+1
\end{pmatrix}$ \\ \hline 
Other R\IIIa$(K_i)$ & $\cdots UOUU \cdots \leftrightarrow \cdots UUOU \cdots$ & $\begin{pmatrix}
a_1 & a_2 & a_3 & a_4 \\
b_1 & b_2 & b_3 & b_4
\end{pmatrix} \leftrightarrow \begin{pmatrix}
a_1 & a_2 & a_3+1 & a_4-1 \\
b_1 & b_2 & b_3-1 & b_4+1
\end{pmatrix}$ \\ \hline 
Other R\III & $\cdots \ \leftrightarrow \ \cdots$ & $\begin{pmatrix}
a_1 & a_2 & a_3 & a_4 \\
b_1 & b_2 & b_3 & b_4
\end{pmatrix} \leftrightarrow \begin{pmatrix}
a_1 & a_2 & a_3 & a_4 \\
b_1 & b_2 & b_3 & b_4
\end{pmatrix}$ \\ \hline 
\end{tabular}
\medskip

\noindent For the Reidemeister moves of type \III ~that are not of type \IIIa, $f(K_i)$ remains unchanged and therefore $T(K_i)$ also remains unchanged. 
For the Reidemeister moves of type \II ~that are not of type \IIa $(K_i)$ or \IIb $(K_i)$ with $f(K_i)=\emptyset$, the change in $M(K_i)$ is the same as in the table. \\

\noindent By the above table, we obtain the following proposition for the switch pair $P(K_i)=\{ a_3+a_4, b_3+b_4 \}$. 

\medskip 
\begin{proposition}
Under a Reidemeister move of type \IIa$(K_i)$, \IIb$(K_i)$, or \IIIc$(K_i)$, exactly one entry of $P(K_i)$ changes by 2. 
The switch pair $P(K_i)$ is invariant under all Reidemeister moves except types \IIa$(K_i)$, \IIb$(K_i)$, and \IIIc$(K_i)$. 
\label{prop-P}
\end{proposition}
\medskip 

\noindent We prove Theorem \ref{thm-P}. 

\medskip 
\begin{proof}[Proof of Theorem \ref{thm-P}. ] 
It immediately follows from Proposition \ref{prop-P}. 
\end{proof}
\medskip 

\noindent We have the following lemma. 

\medskip 
\begin{lemma}
Let $D=K_1 \cup K_2 \cup \cdots \cup K_m$, $D'=K'_1 \cup K'_2 \cup \cdots \cup K'_m$ be diagrams of the same oriented ordered $m$-component link. 
For a knot component $K_i$ ($i=1, 2, \dots , m$), let $P(K_i)=\{ s,t \}$, $P(K'_i)=\{ s', t' \}$, where $s \leq t$ and $s' \leq t'$. 
Any sequence of Reidemeister moves from $D$ to $D'$ must include at least $\frac{1}{2}(|s'-s|+|t'-t|)$ Reidemeister moves of type \IIa $(K_i)$, \IIb $(K_i)$, or \IIIc $(K_i)$. 
\label{lem-P-number}
\end{lemma}
\medskip 

\begin{proof}
Since exactly one entry changes by $2$ by Proposition \ref{prop-P}, we obtain the lower bound. 
\end{proof}

\medskip 
\begin{example}
For the diagrams $D=K_1 \cup K_2$ and $D'=K'_1 \cup K'_2$ of a $2$-component trivial link shown in Figure \ref{fig-R-ex2}, we have $P(K_1)=P(K_2)= \{ 2,2 \}$ and $P(K'_1)=P(K'_2)= \{ 0,4 \}$. 
It follows from Lemma \ref{lem-P-number} that any sequence of Reidemeister moves from $D$ to $D'$ must contain at least two Reidemeister moves of type R\IIa $(K_i)$, R\IIb $(K_i)$, or R\IIIc $(K_i)$ for $i=1$ or $2$. 
\begin{figure}[ht]
\centering
\includegraphics[width=8.5cm]{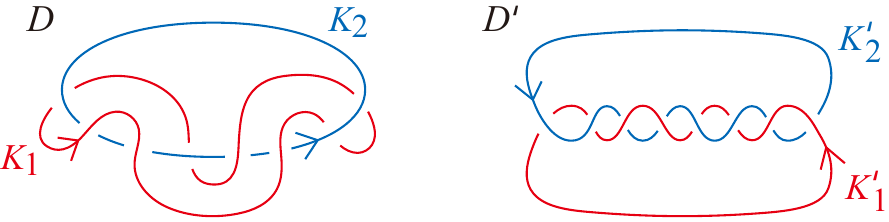}
\caption{Diagrams $D=K_1 \cup K_2$ and $D'=K'_1 \cup K'_2$ with $f(K_1)=f(K_2)=OOOUUOUU$, $f(K'_1)=f(K'_2)=OOUUOOUU$.}
\label{fig-R-ex2}
\end{figure}
\label{ex-R-ex2}
\end{example}
\medskip 

\noindent The diagrams $D=K_1 \cup K_2$ and $D'=K'_1 \cup K'_2$ in Example \ref{ex-R-ex2} have the same OU number $\Phi (K_i)=\Phi (K'_i)=0$, the same number of $O$'s\footnote{The value of $\# O(f(K_i))$ is invariant under all Reidemeister moves except type \II ~involving two distinct components.
} 
$\# O(f(K_i))= \# O(f(K'_i))=4$, and the same non-self bridge number $\frac{p+q}{2}=2$ of $K_i$ for $i=1,2$. 
Hence these invariants cannot distinguish the complexity for $D$ and $D'$. 
In the following example, we observe a pair of diagrams that have the same switch pairs and different OU numbers.

\medskip 
\begin{example}
For the pair of diagrams $D=K_1 \cup K_2$ and $D'=K'_1 \cup K'_2$ of a $2$-component trivial link shown in Figure \ref{fig-Ra}, we have $P(K_1)=P(K'_1)=P(K_2)=P(K'_2)=\{ 2,2 \}$, $\Phi (K_1)=\Phi(K'_1)=\Phi (K'_2)=0$, $\Phi (K_2)=2$. 
It follows from Theorem \ref{thm-OU} that transforming $D$ into $D'$ requires at least one R\IIIa $(K_2)$ move. 
Indeed, $D$ and $D'$ are related by a single R\IIIa $(K_2)$ move that is not an R\IIIc $(K_2)$ move. 
\begin{figure}[ht]
\centering
\includegraphics[width=8cm]{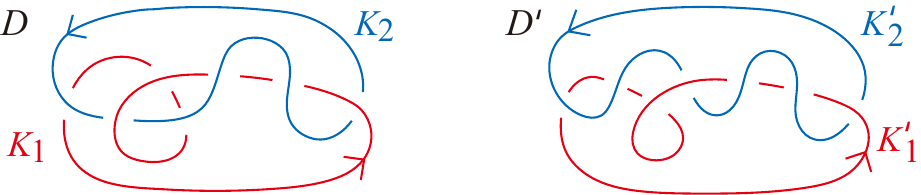}
\caption{Diagrams $D=K_1 \cup K_2$ and $D'=K'_1 \cup K'_2$ with $f(K_1)=f(K'_1)=OUUOUU$, $f(K_2)=OUOOOU$, $f(K'_2)=OOUOOU$. }
\label{fig-Ra}
\end{figure}
\label{ex-Ra}
\end{example}
\medskip 

\noindent The following example shows that there exist infinitely many diagrams of a trivial $2$-component link that are distinguished by the switch pair. 

\medskip 
\begin{example}
Let $k$ be a positive integer and $D=K_1 \cup K_2$ be a closure of the $2$-braid diagram $(\sigma_1^2 \sigma_1^{-2})^k$. 
Then $P(K_1)=P(K_2)=\{ 0, 2k \}$. 
Since the trivial diagram $O=O_1 \cup O_2$ has $P(O_1)=P(O_2)=\{ 0, 0 \}$, transforming $D$ into $O$ requires at least $k$ \IIa $(K_i)$, \IIb $(K_i)$, or \IIIc $(K_i)$ moves for $i=1, 2$ by Lemma \ref{lem-P-number}. 
(See $D'$ in Figure \ref{fig-R-ex2} for $k=2$.) 
Indeed, $D$ can be transformed into $O$ by $k$ R\IIa $(K_1)$ ($=$ R\IIb $(K_2)$) moves and other R\II ~moves. 
\label{ex-P-n}
\end{example}
\medskip 

\noindent Now we prove Theorem \ref{thm-P-R}. 

\medskip 
\begin{proof}[Proof of Theorem \ref{thm-P-R}. ]
It follows immediately from Example \ref{ex-P-n}. 
\end{proof}

\subsection{Jablonowski's diagram}
\label{subsection-J}

\begin{figure}[ht]
\centering
\includegraphics[width=10cm]{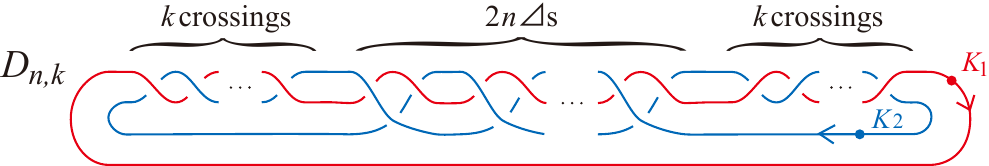}
\caption{Jablonowski's diagram $D_{n,k}$.  }
\label{fig-J}
\end{figure}

Jablonowski's diagram $D_{n,k}$ is a diagram of a trivial $2$-component link with a positive integer $n$ and a positive odd integer $k$ as shown in Figure \ref{fig-J}. 
It was proved in \cite{J} that transforming $D_{n,k}$ into a trivial diagram requires at least four R\III ~moves for any $n \geq 2$ and odd $k \geq 3$. 
Using the OU number, it was proved\footnote{
By the proof of Proposition \ref{prop-J}, this also holds for $n=1$ or $k=1$. }
in \cite{SSS-R3} that transforming $D_{n,k}$ into a trivial diagram requires at least $n$ R\IIIa ~moves for any $n \geq 2$ and odd $k \geq 3$. 
Using the switch pair, we obtain the following proposition. 

\medskip 
\begin{proposition}
Let $D_{n,k}=K_1 \cup K_2$ be the Jablonowski's diagram with knot components $K_1$ and $K_2$ as shown in Figure \ref{fig-J}. 
For each $i=1,2$, transforming $D_{n,k}$ into a trivial diagram requires at least $2n+k-1$ Reidemeister moves of type \IIa $(K_i)$, \IIb $(K_i)$ or \IIIc $(K_i)$ for any $n \geq 1$ and odd $k \geq 1$. 
\label{prop-J}
\end{proposition}
\medskip

\begin{proof}
Suppose that $D_{n,k}$ is oriented as shown in Figure \ref{fig-J}. 
From the non-self OU sequences
\begin{align*}
f(K_1)= & \overbrace{OUO \cdots O}^{k} \ \overbrace{UOUO\cdots UO}^{4n} \ \overbrace{OUO \cdots O}^{k}, \\
f(K_2)= & \overbrace{OU \cdots OU}^{2n} \ \overbrace{UOU\cdots U}^{k} \ \overbrace{OU \cdots OU}^{2n} \ \overbrace{UOU \cdots U}^{k},
\end{align*}
we obtain the tuple pairs 
\begin{align*}
T(K_1)= & \left\{ \left(1, 0, \frac{4n+k-1}{2}, \frac{k-1}{2}\right), \left(1, 0, \frac{k-1}{2}, \frac{4n+k-1}{2} \right) \right\}, \\
T(K_2)= & \left\{ \left(0, 1, \frac{2n+k-1}{2}, \frac{2n+k-1}{2}\right), \left(0, 1, \frac{2n+k-1}{2}, \frac{2n+k-1}{2}\right) \right\}
\end{align*}
and the switch pairs $P(K_1)=P(K_2)=\{ 2n+k-1, 2n+k-1 \}$. 
By Lemma \ref{lem-P-number}, we obtain the lower bound as $2n+k-1$. 
\end{proof}
\medskip

\noindent From the tuple pairs, we can see that the OU numbers are $\Phi (K_1)=2n$, $\Phi (K_2)=0$. 
Proposition \ref{prop-J} shows that the switch pair measures a complexity of $D_{n,k}$ that reflects $k$, not only $n$, as $P(K_1)=P(K_2)=\{ 2n+k-1, 2n+k-1 \}$. 
The following proposition shows that the lower bound given in Proposition \ref{prop-J} is realizable for $i=2$. 

\medskip 
\begin{proposition}
Let $D_{n,k}=K_1 \cup K_2$ be the Jablonowski's diagram with components $K_1$ and $K_2$ as shown in Figure \ref{fig-J}. 
There is a sequence of Reidemeister moves that transform $D_{n,k}$ into the trivial diagram consisting of exactly $\frac{2n+k-1}{2}$ R\IIa $(K_2)$ moves, $\frac{2n+k-1}{2}$ R\IIb $(K_2)$ moves, no R\IIIc $(K_2)$ moves, and other Reidemeister moves for any $n \geq 1$ and odd $k \geq 1$. 
\end{proposition}

\medskip 
\begin{proof}
We consider two cases, (A) $2n>k$ and (B) $2n<k$. 
Recall that $k$ is an odd number and the case $2n=k$ cannot occur. 
\begin{itemize}
\item[(A)] Suppose that $2n>k$. 
Assign indices $1, 2, \dots , 2n$ to the $2n$ $\Delta$'s from right to left. 
Label the crossings and regions with integers $1, 2, \dots , 2n+k-1$ as follows: 
For the upper right $k$ crossings, assign labels $1, 2, \dots , k$ from left to right. 
For each $\Delta_i$ with odd (resp. even) $i$, label the upper right (resp. upper left) crossing with $i$. 
For the upper left $k$ crossings, assign labels $2n+1, 2n+2, \dots , 2n+k-1$ from right to left to the crossings except the leftmost one. 
Label the bigonal region lying between $\Delta_i$ and $\Delta_{i+1}$ with $k+i$ for each odd $i$ ($i=1, 3, \dots , 2n-1$). 
Label the quadrilateral region lying between $\Delta_j$ and $\Delta_{j+1}$ with $k+j$ for each even $j$ ($j=2,4, \dots , 2n-2$). 
(See the upper diagram in Figure \ref{fig-J-2n-1}.) 
\begin{figure}[!htbp]
\centering
\includegraphics[width=15cm]{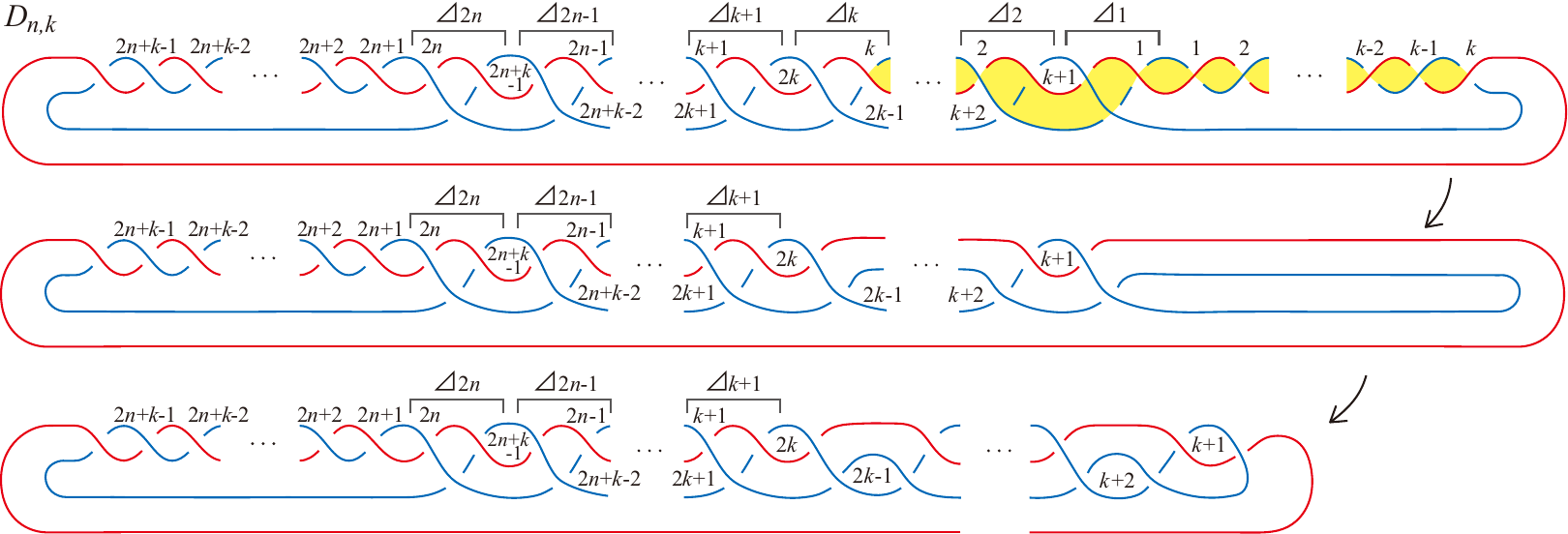}
\caption{Jablonowski's diagram $D_{n,k}$ with labeling ($2n>k$) and transformations of Case A, Step 1. }
\label{fig-J-2n-1}
\end{figure}
We transform $D_{n,k}$ into the trivial diagram, reducing the crossings labeled $1, 2, \dots , 2n+k-1$ in this order, in the following three steps. 
\begin{itemize}
\item[Step 1.] Remove the two crossings labeled $1$ by an R\IIb $(K_2)$ move. 
Next, if $k>1$, along the shaded regions, move the left crossing labeled $2$ to just before the other crossing labeled $2$ by a sequence of R\III ~moves and remove the pair of the crossings labeled $2$ by an R\IIa $(K_2)$ move. 
Note that these R\III ~moves can be performed successively along the shaded regions, as illustrated in Figure \ref{fig-J-2n-1}. 
In the same way, remove the pair of crossings labeled $3, 4, \dots , k$ by sequences of R\III ~moves along the shaded regions and R\IIa $(K_2)$ moves for even labels and R\IIb $(K_2)$ moves for odd labels. 
Apply an RI move, and we obtain the diagram shown at the bottom of Figure \ref{fig-J-2n-1} with labels $k+1, k+2, \dots , 2n+k-1$. 
In total, we apply $\frac{k-1}{2}$ R\IIa $(K_2)$ moves and $\frac{k+1}{2}$ R\IIb $(K_2)$ moves in this step. 
\item[Step 2.] 
\begin{figure}[!htb]
\centering
\includegraphics[width=12cm]{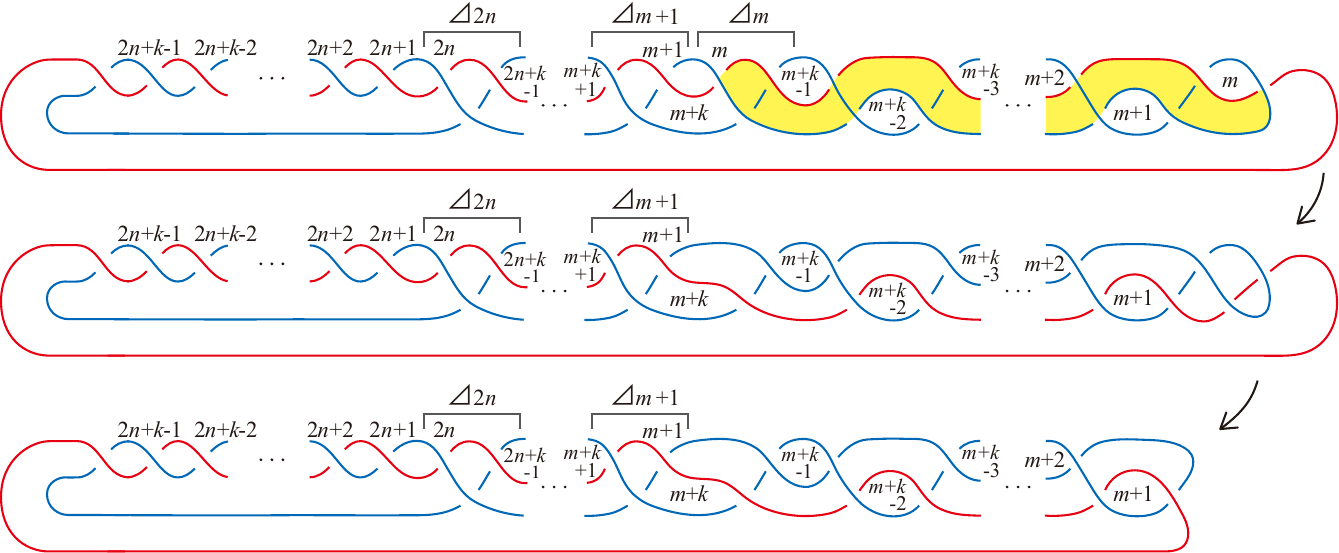}
\caption{Case A, Step 2 for even $m$. }
\label{fig-J-2n-2m}
\end{figure}
\begin{figure}[!htb]
\centering
\includegraphics[width=14.5cm]{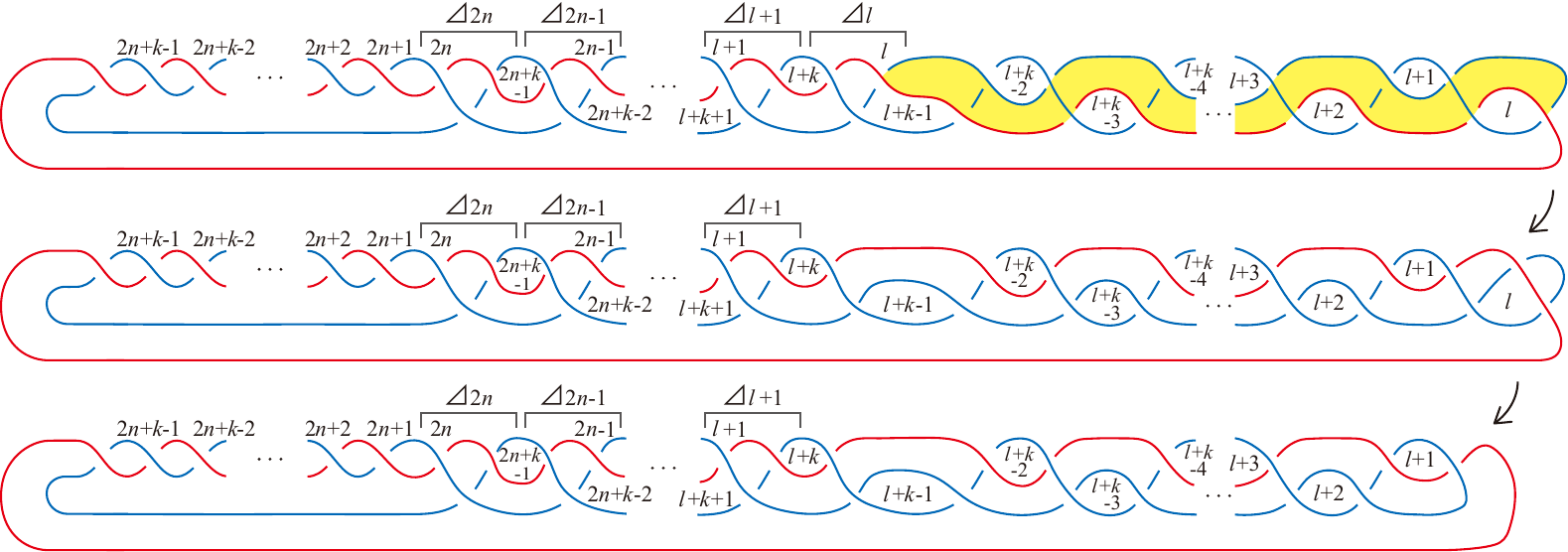}
\caption{Case A, Step 2 for odd $l$. }
\label{fig-J-2n-2l}
\end{figure}
When $m$ is an even number (resp.~$l$ is an odd number), apply R\III ~moves along the shaded regions to move the crossing labeled $m$ (resp.~$l$) to the right-hand side, and apply an R\IIa $(K_2)$ move (resp.~R\IIb $(K_2)$ move) and an RI move as shown in Figure \ref{fig-J-2n-2m} (resp.~\ref{fig-J-2n-2l}). 
Apply the above transformations for $m=k+1$, $l=k+2$, $m=k+3, \dots$, $l=2n-1$, $m=2n$. 
We obtain the diagram shown in Figure \ref{fig-J-2n-2} with labels $2n+1, 2n+2, \dots , 2n+k-1$. 
When $n=k=1$, apply the above transformation once for $m=k+1=2n=2$. 
\begin{figure}[!htb]
\centering
\includegraphics[width=9.5cm]{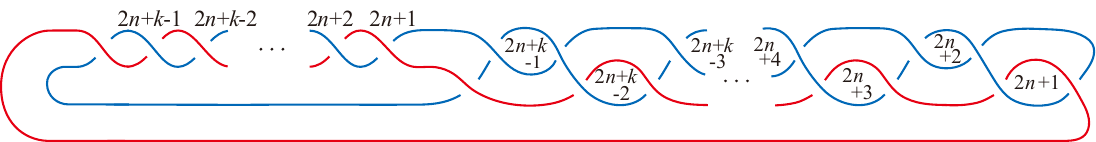}
\caption{The resulting diagram of Case A, Step 2.}
\label{fig-J-2n-2}
\end{figure}
In total, we apply $\frac{2n-k+1}{2}$ R\IIa $(K_2)$ moves and $\frac{2n-k-1}{2}$ R\IIb $(K_2)$ moves in this step. 
\item[Step 3.] 
When $l$ is an odd number (resp.~$m$ is an even number), apply R\III ~moves along the shaded regions to move the crossing labeled $l$ (resp.~$m$) to the right-hand side, and apply an R\IIb $(K_2)$ move (resp.~R\IIa $(K_2)$ move) and an RI move as shown in Figure \ref{fig-J-2n-3l} (resp.~\ref{fig-J-2n-3m}). 
\begin{figure}[!htb]
\centering
\includegraphics[width=9cm]{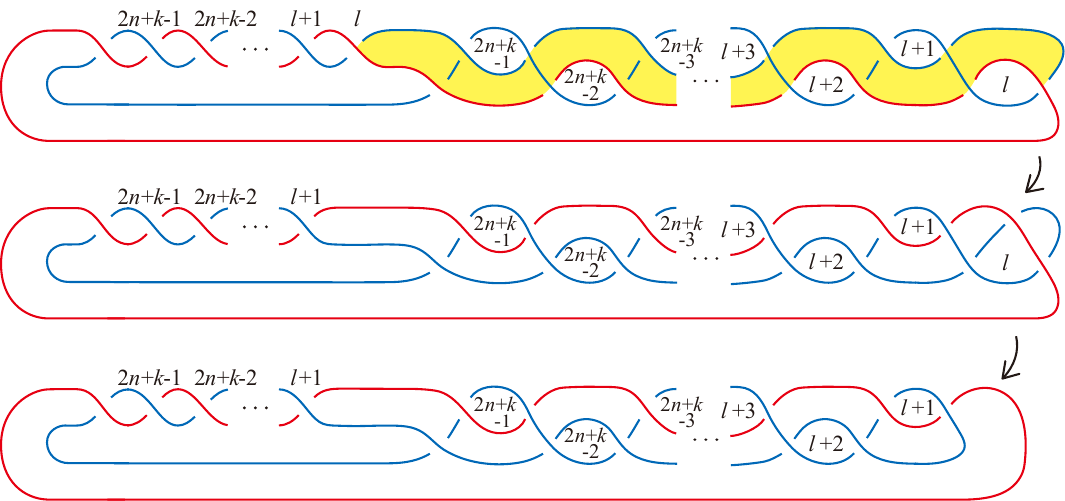}
\caption{Case A, Step 3 for odd $l$. }
\label{fig-J-2n-3l}
\end{figure}
\begin{figure}[!htb]
\centering
\includegraphics[width=8.5cm]{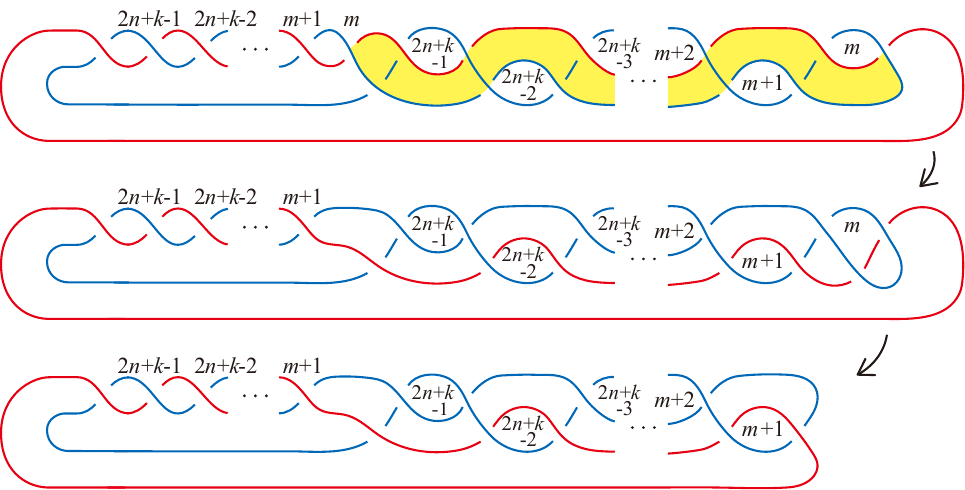}
\caption{Case A, Step 3 for even $m$. }
\label{fig-J-2n-3m}
\end{figure}
Apply these transformations for $l=2n+1$, $m=2n+2, \dots$, $l=2n+k-2$, and $m=2n+k-1$. 
Then we obtain a diagram with two non-self crossings. 
By applying an R\II ~move that is not an R\IIa $(K_2)$ or R\IIb $(K_2)$ move, we obtain a trivial diagram. 
In total, we apply $\frac{k-1}{2}$ R\IIa $(K_2)$ moves and $\frac{k-1}{2}$ R\IIb $(K_2)$ moves in this step.  
\end{itemize}
\item[(B)] Suppose that $2n<k$. 
Label the crossings and regions with the integers $1, 2, \dots , 2n+k-1$ as shown in Figure \ref{fig-J-k-1}. 
Note that $k\geq 3$ by $k>2n$ and $n \geq 1$. 
\begin{figure}[!htb]
\centering
\includegraphics[width=15cm]{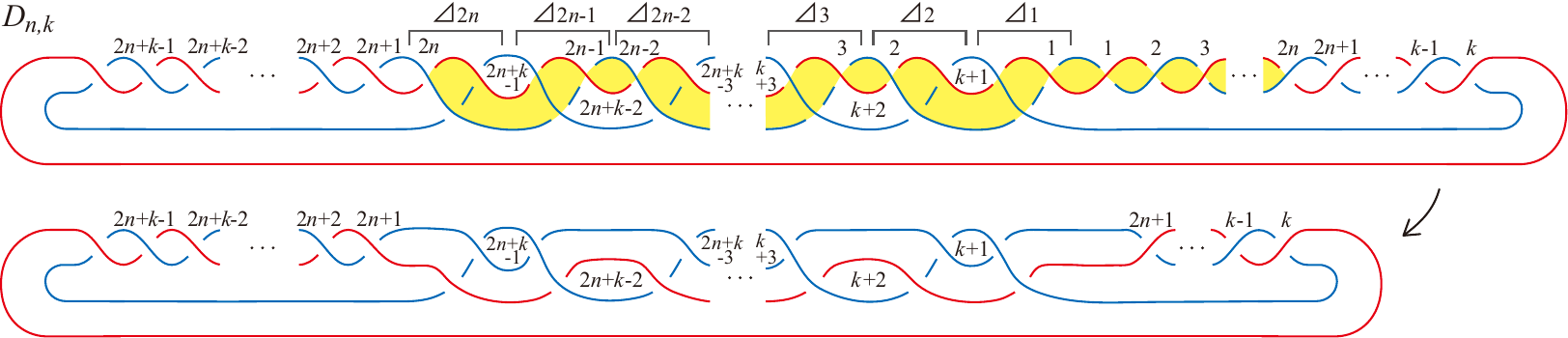}
\caption{Jablonowski's diagram $D_{n,k}$ with labeling ($2n<k$) and transformations of Case B, Step 1. }
\label{fig-J-k-1}
\end{figure}
We transform $D_{n,k}$ into the trivial diagram in the following three steps. 
\begin{itemize}
\item[Step 1.] 
As in Case (A), remove the pair of crossings labeled $1, 2, \dots , 2n$ by sequences of R\III ~moves along the shaded regions and R\IIa $(K_2)$ or R\IIb $(K_2)$ moves as shown in Figure \ref{fig-J-k-1}. 
We obtain the diagram shown at the bottom of Figure \ref{fig-J-k-1} with labels $2n+1, 2n+2, \dots , 2n+k-1$. 
In total, we apply $n$ R\IIb $(K_2)$ moves and $n$ R\IIa $(K_2)$ moves in this step. 
\item[Step 2.] 
Remove the pair of crossings labeled $2n+1, 2n+2, \dots , k$ by sequences of R\III ~moves along the shaded regions and R\IIa $(K_2)$ or R\IIb $(K_2)$ moves as shown in Figure \ref{fig-J-k-2}. 
Apply an RI move, and we obtain the diagram shown at the bottom of Figure \ref{fig-J-k-2} with labels $k+1, k+2, \dots , 2n+k-1$. 
In total, we apply $\frac{k-2n-1}{2}$ R\IIa $(K_2)$ moves and $\frac{k-2n+1}{2}$ R\IIb $(K_2)$ moves in this step. 
\begin{figure}[!htb]
\centering
\includegraphics[width=12.5cm]{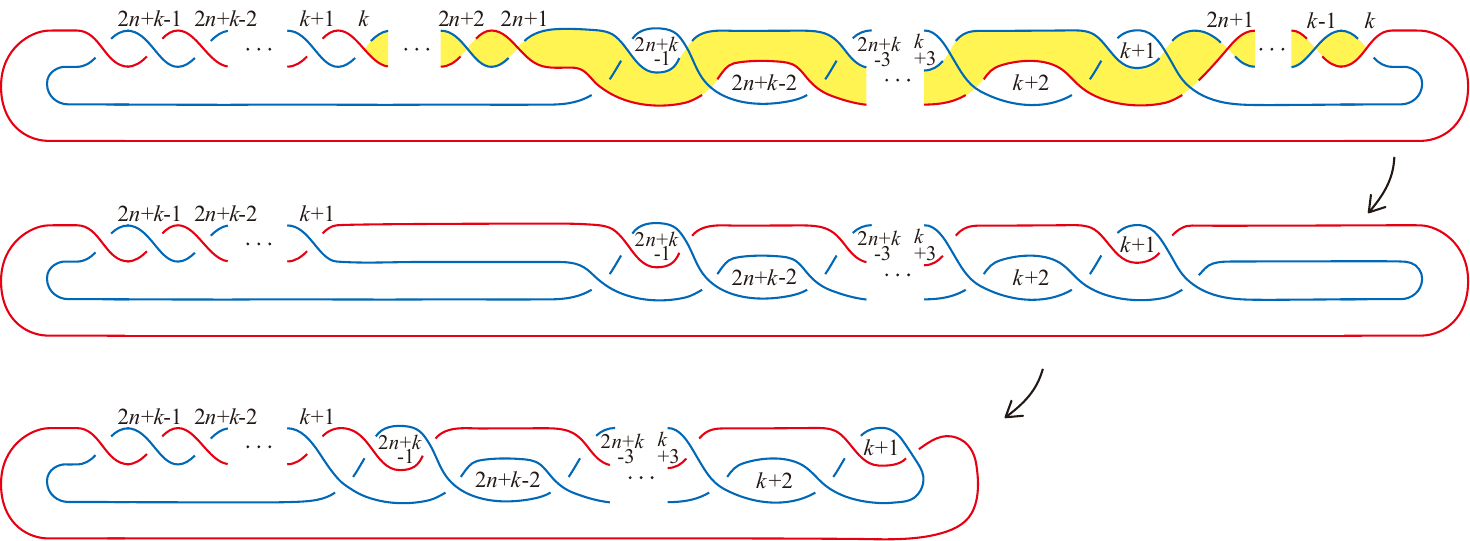}
\caption{Case B, Step 2. }
\label{fig-J-k-2}
\end{figure}
\item[Step 3.] Apply the transformations shown in Figures \ref{fig-J-2n-3l} and \ref{fig-J-2n-3m} for $m=k+1$, $l=k+2, \dots$ and $m=2n+k-1$. 
Then we obtain a diagram with two non-self crossings. 
By applying an R\II ~move that is not an R\IIa $(K_2)$ or R\IIb $(K_2)$ move, we obtain a trivial diagram. 
In total, we apply $n$ R\IIa $(K_2)$ moves and $n-1$ R\IIb $(K_2)$ moves in this step. 
\end{itemize}
\end{itemize}
Note that none of the R\III ~moves in the above procedures is an R\IIIc $(K_2)$ move since $K_1$ has no self-crossings in each step and any trigonal region has a self crossing of $K_2$. 
In cases (A) and (B) for any $n \geq 1$ and odd $k \geq 1$, we obtain a trivial diagram from $D_{n,k}$ by exactly $\frac{2n+k-1}{2}$ R\IIa $(K_2)$ moves, $\frac{2n+k-1}{2}$ R\IIb $(K_2)$ moves, no R\IIIc $(K_2)$ moves, and other Reidemeister moves. 
\end{proof}
\medskip 

\noindent Using the OU number, the switch pair and the writhe, we obtain the following corollary. 

\medskip 
\begin{corollary}
Transforming Jablonowski's diagram $D_{n,k}$ into the trivial diagram requires at least $5n+k-1$ Reidemeister moves for any $n \geq 1$ and odd $k \geq 1$. 
More specifically, any sequence of Reidemeister moves that transform $D_{n,k}$ into the trivial diagram must include at least $n$ R\IIIa $(K_1)$ moves, $2n+k-1$ R\IIa $(K_2)$, R\IIb $(K_2)$ or R\IIIc $(K_2)$ moves, and $2n$ RI moves on $K_2$, where $D_{n,k}=K_1 \cup K_2$ is ordered as shown in Figure \ref{fig-J}.  
\end{corollary}
\medskip 

\begin{proof}
Since the OU number of $K_1$ is $\Phi (K_1)=2n$ and each R\IIIa $(K_1)$ move changes the OU number by at most two, transforming $D_{n,k}$ into the trivial diagram requires at least $n$ R\IIIa $(K_1)$ moves. 
Since an R\IIIc $(K_2)$ move, which is a special case of an R\IIIa $(K_2)$ move, cannot be of type \IIIa $(K_1)$, it follows from Proposition \ref{prop-J} that transforming $D_{n,k}$ into the trivial diagram requires at least $n$ R\IIIa $(K_1)$ moves and also at least $2n+k-1$ R\IIa $(K_2)$, R\IIb $(K_2)$, or R\IIIc $(K_2)$ moves. 

The sum of the signs of self-crossings of $K_2$, denoted by $w(K_2)$, is $-2n$ since each self-crossing in $\Delta_i$ is a negative crossing. 
Note that $w(K_2)$ is invariant under all Reidemeister moves except for RI moves on $K_2$, and each RI move on $K_2$ changes $w(K_2)$ by $\pm 1$. 
Hence, transforming $D_{n,k}$ into the trivial diagram requires at least $2n$ RI moves on $K_2$. 
Since these three classes of Reidemeister moves are pairwise disjoint, we obtain the lower bound $5n+k-1$ on the total number of Reidemeister moves. 
\end{proof}

\section*{Acknowledgments}
This work was partially supported by the JSPS KAKENHI Grant Number JP21K03263 and JST CREST, Japan, Grant Number JPMJCR25Q3.

\end{document}